\documentclass[11pt,reqno]{amsart}
\usepackage{amsmath,amssymb}
\usepackage[letterpaper,textwidth=5.25in,textheight=8.15in,centering]{geometry}
\usepackage[hidelinks]{hyperref}
\newtheorem{theorem}{Theorem}[section]
\newtheorem{lemma}[theorem]{Lemma}
\newtheorem{prop}[theorem]{Proposition}
\newtheorem{cor}[theorem]{Corollary}
\newcommand{\ZF}{\mathsf{ZF}}
\newcommand{\supp}{\operatorname{supp}}
\newcommand{\spn}{\operatorname{span}}
\newcommand{\id}{\mathrm{id}}
\newcommand{\ret}{\mathrel{\trianglelefteq}}
\title{Bases over a fixed field and the axiom of choice}
\author{Zihao Guo}
\date{}
\begin{document}
\begin{abstract}
We prove in ZF that, for any fixed field \(K\), the assertion that every \(K\)-vector space has a basis implies the axiom of choice. The proof constructs a linear retraction from the space of all matrices on an infinite ordinal to its subspace of finite-rank matrices. This retraction yields transversals for arbitrary partitions of ordinal power sets. We also give a permutation model with atoms in which every vector space over one fixed field of characteristic two has a basis, although choice for pairs fails.
\end{abstract}
\maketitle
\section{Introduction}
Blass \cite{blass} proved that the existence of bases for all vector spaces implies the axiom of choice. In his construction the scalar field depends on the family of sets to which choice is to be applied. This raises the question whether the same implication holds when the field is prescribed, even when it has only two elements. Morillon \cite[Question 1]{morillon} asked whether the basis assertion over \(\mathbb F_2\) or over \(\mathbb Q\) implies choice, and whether the assertions for all finite prime fields together suffice. Tran posed the fixed-field question in \cite[Problem 6.1]{problems}.

\begin{theorem}\label{main}
In \(\ZF\), for every field \(K\), the following are equivalent:
\begin{enumerate}
\item Every vector space over \(K\) has a Hamel basis.
\item The axiom of choice holds.
\end{enumerate}
\end{theorem}
In particular, the assertion that there exists even one field over which every vector space has a basis is equivalent to choice in pure ZF. This is the existential form of the problem raised by Bleicher \cite{bleicher} and discussed by Tachtsis \cite[Section 2]{tachtsis}.

Here and below, fields are commutative. The hypothesis gives some basis of each space. For the basis-extraction principle, which requires every generating set to contain a basis, Keremedis obtained the choice implication over \(\mathbb F_2\) and \(\mathbb Q\) \cite{keremedis1996,keremedis1998}, and Howard proved it for any prescribed field \cite{howard}. For basis existence alone, Keremedis showed that the assertion over \(\mathbb Q\) gives a choice function on an infinite subfamily of every infinite well-ordered family of pairs \cite{keremedis2001}. Howard and Tachtsis studied the strength of related vector-space principles over specific fields \cite{howardtachtsis}.

Fernandes, Mezabarba and Rodrigues \cite{fmr} prove that the basis assertion for all characteristic-zero fields implies choice without Foundation. In our argument the field stays fixed, and the final passage from well-ordering ordinal power sets to well-ordering arbitrary sets uses Foundation.

Consider a partition \(\mathcal C\) of \(X=2^\kappa\), where \(\kappa\) is an infinite initial ordinal. For a set \(Y\), write \(K^{(Y)}\) for the free space on \(Y\), with standard vectors \(e_y\) for \(y\in Y\). The partition induces a surjection between free spaces,
\[
             K^{(X)}\longrightarrow K^{(\mathcal C)},\qquad e_x\longmapsto e_{[x]} .
\]
A complement to its kernel gives each \(e_C\) a distinguished lift. The support of this lift meets \(C\) in a finite nonempty set, from which the lexicographic order on \(X\) singles out a point. The difficulty is to construct the complement from the existence of arbitrary bases.

To build this complement, we first prove that well-ordered direct sums of copies of a function space are injective. We use this to split the inclusion of the finite-rank matrices in \(K^{\kappa\times\kappa}\). The key finiteness comes from expanding each row in a basis of \(W=K^\kappa\). For each basis matrix, the outer-product indices with a nonzero coefficient contribution can be grouped by the first row in which their second factor occurs. Each group is finite and can be handled uniformly by polynomial interpolation. The resulting retraction makes \(W\otimes_K W\) a retract of \(W\). Iterating it gives the injectivity of the free space on \(2^\kappa\) and, with a further basis decomposition, the injectivity of its subspaces.

\section{Well-ordered sums of function spaces}
Fix \(K\) and assume that every \(K\)-space has a basis. Write \(U\ret V\) if there are linear maps \(s:U\to V\), \(r:V\to U\) with \(rs=\id_U\). A space is injective if every linear map into it extends along every subspace inclusion. Retracts of injectives are injective. Superscripts \(I\) and \((I)\) denote the full product and the finite-support direct sum, respectively.

\label{scalar-extension}Morillon \cite[Proposition 4]{morillon} proved that the basis hypothesis gives a linear section of the restriction map \(E^*\to N^*\) for every subspace \(N\subseteq E\). Applying the section to each coordinate functional of a map \(N\to K^I\) shows that \(K^I\) is injective. Here is a direct proof. Given a nonzero functional \(f:N\to K\) on \(N\subset E\), choose \(a\in N\) with \(f(a)=1\). In a basis of \(E/\ker f\), some coordinate is nonzero at the image of \(a\). Normalize this coordinate at \(a\) and pull back to \(E\). It extends \(f\), since \(v-f(v)a\in\ker f\) for \(v\in N\). For a map \(N\to K^I\) with coordinates \(f_i\), extend the single functional \((v_i)\mapsto\sum_i f_i(v_i)\) from \(N^{(I)}\) to \(E^{(I)}\) and restrict to the individual summands.

\begin{lemma}\label{ordered-basis}
A well-ordered family of linear forms separating points of a finite-dimensional space \(L\) determines an ordered basis of \(L\).
\end{lemma}
\begin{proof}
Keep each form that increases the span of those already kept. Every form in the original family is in their span, and separation of points implies that this span is all of \(L^*\). Evaluation at the retained forms gives an isomorphism \(L\to K^{\dim L}\). Take the inverse images of its standard vectors in order.
\end{proof}

\begin{lemma}\label{small}For every ordinal \(\theta\), \(K^{(\theta)}\ret K^\theta\), with its usual inclusion.\end{lemma}
\begin{proof}
Fix a basis \(B\) of \(K^\theta\). When the unit vectors \(e_\xi\) are expanded in this basis in order of \(\xi<\theta\), let \(F_\xi\) be the finite set of basis elements appearing for the first time at \(\xi\). The spaces \(\spn F_\xi\) form a direct sum \(U\) containing all the unit vectors. By Lemma~\ref{ordered-basis}, coordinate evaluation on \(K^\theta\) gives each summand an ordered finite basis. Concatenating these bases in ordinal order gives a well-ordered basis of \(U\). Scan this basis modulo \(K^{(\theta)}\), retaining each vector whose image enlarges the span. The retained images are independent and span the quotient, since every omitted image lies in the span of the preceding retained images. If \(C\) is the span of their lifts, then \(U=K^{(\theta)}\oplus C\), and
\[
 K^\theta=K^{(\theta)}\oplus
   \left(C\oplus\spn\left(B\setminus\bigcup_{\xi<\theta}F_\xi\right)\right).
\]
\end{proof}

\begin{theorem}\label{sums}For every set \(I\) and ordinal \(\mu\), the direct sum \((K^I)^{(\mu)}\) is injective.\end{theorem}
\begin{proof}
Put \(W=K^I\). Our ambient space will consist of matrices with rows in \(K^{(\theta)}\), for an ordinal \(\theta\) large enough to supply a fresh column at every stage. Put
\[
 D=\mu\sqcup(\mu\times W\times I\times\omega),\qquad
 \theta=h(\mathcal P(D)),
\]
where \(h(Y)\) is the Hartogs number of \(Y\). No subset of \(D\) maps onto \(\theta\), since the fibers would embed \(\theta\) in \(\mathcal P(D)\). By Lemma~\ref{small}, applied with the same retraction on each row, \(V=(K^{(\theta)})^I\) is a retract of \(K^{I\times\theta}\) and hence injective.

Fix a basis \(B\) of \(V\). Let \(j_\alpha:W\to V\) insert a vector in column \(\alpha\), and let \(d_\alpha:V\to W\) read that column. Write \(S_\alpha=\bigcup_{w\in W}\supp_B(j_\alpha w)\). For \(w\in W,t\in I\) put
\[
 E(\alpha,w,t)=\bigcup_{b\in\supp_B(j_\alpha w)}\supp_\theta b(t).
\]
This finite set of ordinals records all columns used in row \(t\) by the basis terms of \(j_\alpha w\).

At stage \(i<\mu\), exclude the columns \(\alpha_j\) already used and all members of \(E(\alpha_j,w,t)\) for \(j<i,w\in W,t\in I\). The excluded set is the image of
\[
 \{j:j<i\}\sqcup\{(j,w,t,n):j<i,\ w\in W,\ t\in I,\
                                    n<|E(\alpha_j,w,t)|\}\subseteq D.
\]
Send \(j\) to \(\alpha_j\) and send each tuple to the \(n\)-th member of \(E(\alpha_j,w,t)\) in increasing order, starting at \(n=0\). By the choice of \(\theta\) this image is proper. Take its least omitted column as \(\alpha_i\). Thus \(d_{\alpha_i}\) vanishes on every basis element of every earlier \(S_{\alpha_j}\).

Let \(P_i\) be the basis projection onto the span of \(S_{\alpha_i}\setminus\bigcup_{j<i}S_{\alpha_j}\). Then
\[
                d_{\alpha_i}P_i j_{\alpha_i}=\id_W.
\]
Indeed, all terms discarded from \(j_{\alpha_i}w\) vanish in column \(\alpha_i\). The coordinate sets of these projections are disjoint. Hence \(v\mapsto(d_{\alpha_i}P_i v)_{i<\mu}\) takes values in the direct sum, since \(\supp_B(v)\) is finite. Define the embedding on summand \(i\) by \(P_i j_{\alpha_i}\). The product \(P_jP_i\) is zero for \(j\ne i\), since the projections have disjoint basis supports. Thus on summand \(i\) the composite has \(j\)-th component \(d_{\alpha_j}P_jP_i j_{\alpha_i}\), which is zero for \(j\ne i\) and the identity for \(j=i\). This realizes \(W^{(\mu)}\) as a retract of \(V\).
\end{proof}

\section{A retraction onto the finite-rank matrices}
Fix an infinite initial ordinal \(\kappa\), and write \(W=K^\kappa\), \(M=K^{\kappa\times\kappa}\). Let \(R\subseteq M\) consist of the matrices whose rows span a finite-dimensional space. To realize \(R\) as a retract we will need coordinates for finite sets of tuples over \(K\). These can be constructed using only the order of the input coordinates.

\begin{lemma}\label{interpolation}
For each ordinal \(\lambda\) there is a uniform assignment of a splitting \(K^{(F)}\ret K^{(\omega)}\) to every finite \(F\subseteq K^\lambda\).
\end{lemma}
\begin{proof}
Well order the monomials in \(\lambda\) variables by degree and then by their sorted index tuples. Their restrictions span \(K^F\): for \(x\in F\) the polynomial
\[
 \prod_{y\in F\setminus\{x\}}\frac{X_{t_y}-y(t_y)}{x(t_y)-y(t_y)}
\]
restricts to the indicator of \(x\), where \(t_y\) is the first coordinate separating \(x\) and \(y\). Thus the forms \(a\mapsto\sum_{x\in F}a_x m(x)\), in monomial order, separate points of \(K^{(F)}\). Lemma~\ref{ordered-basis} gives coordinates in \(K^{|F|}\). Pad these by zeros and use truncation for the retraction. The order of the monomials and \(F\) determine both maps.
\end{proof}

\begin{theorem}\label{matrix}The inclusion \(R\hookrightarrow M\) has a linear retraction. Under the outer-product identification of \(W\otimes_K W\) with \(R\), this gives \(W\otimes_K W\ret W\).\end{theorem}
\begin{proof}
Fix bases \(H\) of \(W\) and \(B\) of \(M\). For \(q\in H\) let \(v_q(T)\in W\) record the \(q\)-coefficients of the rows of \(T\in M\). For \(p\in H\) put \(L_{p,q}(T)=\operatorname{coef}_p(v_q(T))\). For \(p,q,u,v\in H\), the outer product \(A_{u,v}(i,j)=u(i)v(j)\) satisfies
\[
                    L_{p,q}(A_{u,v})=\delta_{p,u}\delta_{q,v}.
\]
Thus the outer products indexed by \(H^2\) freely span the image of \(W\otimes W\). This image consists precisely of the matrices with finite-dimensional row space, by expanding the rows in any one finite basis of that space.

\emph{Splitting the map that forgets the matrix index.} For \(d=(p,q)\), expand \(A_d=\sum_b c_{b,d}b\). Keep the occurrences \((b,d)\) with \(c_{b,d}L_d(b)\ne0\), and denote their set by \(O\). There are only finitely many occurrences of each \(d\), because the expansion of \(A_d\) is finite. Define
\[
 s(e_d)=\sum_{b:(b,d)\in O} c_{b,d} L_d(b)e_{(b,d)},\qquad
 r(e_{(b,d)})=e_d .
\]
The weights sum to \(L_d(A_d)=1\), so \(rs=\id\). This gives \(K^{(H^2)}\ret K^{(O)}\).

\emph{Splitting over the finite fibers.} Assign \((b,p,q)\) to \((b,i)\) where \(i\) is the first row of \(b\) in which \(q\) occurs. Such a row exists since \(L_{p,q}(b)\ne0\). For fixed \((b,i)\) the fiber is finite: \(q\) occurs in the finite expansion of row \(i\), and \(p\) in the finite expansion of \(v_q(b)\). Let \(F_{b,i}\subseteq H^2\) be the set of pairs in this fiber. Regard them as elements of \(K^{2\times\kappa}\), with its coordinates reindexed by an ordinal using a fixed bijection. Then
\(K^{(O)}\cong\bigoplus_{(b,i)\in B\times\kappa} K^{(F_{b,i})}\).
On each summand take the embedding from Lemma~\ref{interpolation} into a copy of \(K^{(\omega)}\) indexed by \((b,i)\). In the opposite direction use the retraction from the same lemma on that copy. Each map acts separately on the summands and preserves finite support in \((b,i)\). Their composition on \(K^{(O)}\) is the identity. Hence
\[
 K^{(H^2)}\ret K^{(O)}\ret K^{(B\times\kappa\times\omega)}
                 \cong M^{(\kappa\times\omega)} .
\]
The index set \(\kappa\times\omega\) can be reindexed by \(\kappa\), so the last space is injective by Theorem~\ref{sums}. The finite-rank space is therefore injective, so its identity extends along its inclusion in \(M\). Finally \(M\cong W\) since \(\kappa\times\kappa\cong\kappa\) for infinite well-ordered cardinals in ZF.
\end{proof}

\section{Free spaces and transversals}
Fix an infinite initial ordinal \(\kappa\). Put \(W=K^\kappa\) and fix a basis \(H\) of \(W\).
\begin{prop}\label{free}For \(X=2^\kappa\), the free space \(K^{(X)}\) is injective.\end{prop}
\begin{proof}
Fix a splitting \(W\otimes W\ret W\) from Theorem~\ref{matrix}. Tensoring the maps for \(W^{\otimes n}\ret W\) with \(\id_W\) and composing with this fixed splitting gives the maps for \(n+1\), starting with \(\id_W\) for \(n=1\). Consequently
\[
 Z=\bigoplus_{n\ge1,\,j<\omega}W^{\otimes n}\ret W^{(\omega)} .
\]
The right side is injective by Theorem~\ref{sums}. In component \((n,j)\) of \(Z\) use the tensor words of length \(n\) on the basis \(H\).

Index the coordinates of \(W\) by pairs \((J,a)\) with \(J\subset\kappa\) finite and \(a\in2^J\), using a fixed bijection with \(\kappa\). For \(x\in X\), let \(g_x(J,a)\) be the indicator of \(x|_J=a\), with values in \(K\). These vectors are independent, since a single finite \(J\) separates any given finite family of distinct \(x\)'s. Write \(F_x=\supp_H(g_x)\). For fixed \(F\) at most \(|F|\) labels have \(F_x=F\), by independence in \(\spn F\). The lexicographic order on \(X\) induces an increasing enumeration of this finite set of labels. Let \(j_x\) be the position of \(x\) in that enumeration.

In component \((|F_x|,j_x)\) take the set \(A_x\) of all words listing \(F_x\) exactly once. Each is a nonempty finite set of basis vectors. The sets are disjoint: a word determines \(F_x\), and its component distinguishes the labels with that support. Thus \(z_x=\sum_{\ell\in A_x}\ell\) are independent. The functional sending every \(z_x\) to \(1\) extends to \(f:Z\to K\) by the injectivity of \(K\cong K^{\{0\}}\) proved in Section~\ref{scalar-extension}. The embedding \(e_x\mapsto z_x\) has left inverse given on \(\ell\in A_x\) by \(\ell\mapsto f(\ell)e_x\), and zero on all other basis vectors. Thus \(K^{(X)}\) is a retract of the injective space \(Z\), and is itself injective.
\end{proof}

\begin{prop}\label{free-subspaces}
Every subspace of \(K^{(X)}\), for \(X=2^\kappa\), is injective.
\end{prop}
\begin{proof}

Fix a basis of a subspace \(N\subseteq K^{(X)}\) and group its elements by their exact support \(F\subset X\). Each group spans a subspace of \(K^F\). Order the finite set \(F\) lexicographically and apply Lemma~\ref{ordered-basis} to the coordinate evaluations. The ordered bases so obtained, taken together, form a basis of \(N\), since the original groups span a direct sum. The basis of the group indexed by \(F\) has at most \(|F|\) vectors, so the new basis is indexed by a subset of \([X]^{<\omega}\times\omega\). To encode \((F,n)\), list \(F\) in increasing lexicographic order as \((x_i)_{i<m}\). Use two disjoint copies of \(\omega\) to mark \(m\) and \(n\), and record \(x_i(\alpha)\) at \((i,\alpha)\) in a third block \(\omega\times\kappa\), padding unused rows with zeros. The combined coordinate set has cardinality \(\kappa\), giving an injection into \(X\). If \(J\) is the index set of the new basis and \(j:J\hookrightarrow X\) is the resulting injection, identify \(N\) with \(K^{(J)}\). Send its standard vector at \(a\in J\) to \(e_{j(a)}\), and retract by keeping those coordinates and transporting them back to \(J\). Thus \(N\) is isomorphic to a direct summand of \(K^{(X)}\), which is injective by Proposition~\ref{free}.
\end{proof}

\begin{cor}\label{select}Every partition of \(2^\kappa\) has a transversal.\end{cor}
\begin{proof}
For the surjection \(\pi:e_x\mapsto e_{[x]}\) of the introduction, Proposition~\ref{free-subspaces} gives a retraction onto \(\ker\pi\). Its kernel is a complement, on which \(\pi\) is an isomorphism. The lift of \(e_C\) in this complement has coefficient sum \(1\) on \(C\). Select the lexicographically least point of its finite support in \(C\).
\end{proof}

\begin{cor}\label{ordinal-powersets}
Every ordinal power set is well-orderable.
\end{cor}
\begin{proof}
Fix an ordinal \(\gamma\).
Identify \(Y=2^\gamma\) with \(\mathcal P(\gamma)\), and put \(\eta=h(Y)\). For an injection \(s:\delta\to Y\) with \(\delta<\eta\) and \(y\in Y\setminus\operatorname{ran}s\), let
\[
 R_s=\{(\xi,\alpha)\in\eta\times\gamma:\xi<\delta,\ \alpha\in s(\xi)\}.
\]
Use \(R_s\sqcup\{\delta\}\sqcup y\) to code the pair \((s,y)\) in the power set of \((\eta\times\gamma)\sqcup\eta\sqcup\gamma\). The middle block records the domain, so the code recovers \(s\) even when some entries are empty. This well-orderable coordinate set embeds in an infinite initial ordinal \(\kappa\). Partition the resulting subset of \(2^\kappa\) by \(s\), and give all points outside it singleton blocks. Corollary~\ref{select} supplies a specified point \(y_s\) for every extendible \(s\).

Define \(s_0=\varnothing\). At stage \(\xi+1\le\eta\), keep \(s_{\xi+1}=s_\xi\) if its range is \(Y\). Otherwise append \(y_{s_\xi}\) to \(s_\xi\). At limit stages take unions. At each stage \(\xi<\eta\), the domain of \(s_\xi\) is an ordinal at most \(\xi\), so the rule applies. If no stage before \(\eta\) exhausts \(Y\), then \(s_\eta\) is an injection from \(\eta\) into \(Y\), a contradiction. Thus \(Y\) is well-orderable.
\end{proof}

\begin{proof}[Proof of Theorem~\ref{main}]
Assume that every \(K\)-vector space has a basis. By Corollary~\ref{ordinal-powersets}, every ordinal power set is well-orderable. For the last implication we use Rubin's argument \cite{rubin} and \cite[Part I, Section 5, form PW]{rubinrubin}. Let \(a\) be any set, put \(T=\operatorname{tc}(\{a\})\), the least transitive set containing \(a\) as an element, and set \(\nu=h(T)\). If \(u\in T\) and \(T_u=\operatorname{tc}(\{u\})\) is well-orderable, then \(T_u\subseteq T\) is in bijection with some ordinal below \(\nu\). A code for \(u\) consists of a subset \(A\subseteq\nu\), a relation \(E\subseteq A\times A\) isomorphic to membership on \(T_u\), and a node \(\delta\in A\) corresponding to \(u\) under this isomorphism. Record these in the respective blocks of
\[
                  \nu\sqcup(\nu\times\nu)\sqcup\nu
\]
as \(A\), \(E\), and \(\{\delta\}\). This fixed coordinate set is well-orderable, so its power set has a well-order by Corollary~\ref{ordinal-powersets}. Assign each encodable object its least code. The Mostowski collapse of \((A,E)\) is unique, and the image of \(\delta\) under the collapse recovers \(u\). Thus distinct objects have distinct least codes.

If some \(u\in T\) is unencodable, Foundation gives a membership-minimal such \(u\). For each \(v\in u\), \(T_v\) is well-orderable. Every proper descendant \(w\) of \(u\) belongs to some such \(T_v\), and \(T_w\subseteq T_v\), so \(w\) has a code. The least codes now well-order the set of all proper descendants of \(u\). Adjoining \(u\) gives a well-order of \(T_u\), a contradiction. Consequently every set is well-orderable, which is equivalent to choice. Conversely, choice gives a basis by Zorn's lemma.
\end{proof}

\section{The boundary with atoms}
The last appeal to Rubin concerns the underlying universe of sets. Morillon \cite[p.~424]{morillon}, using a result of Keremedis, notes that the basis assertion over \(\mathbb Q\) fails in the second Fraenkel model. In the same model, a field on which the permutations act nontrivially can satisfy the basis assertion.
\begin{prop}In the second Fraenkel permutation model there is a field \(K\) of characteristic two over which every vector space has a well-orderable basis, although choice for pairs fails.\end{prop}
\begin{proof}
Work over a ground universe of ZFA with choice. Partition the atoms into pairs \(P_n\), \(n<\omega\), and let \(G=\prod_{n<\omega}C_2\) act by independent flips within the pairs. The permutation model consists of the hereditarily symmetric objects for the normal filter generated by the pointwise stabilizers of finite sets of atoms. For this model see also \cite{tachtsis}. The sequence of pairs has no choice function in the permutation model: a swap outside a finite support changes any candidate. In that model take \(K=\mathbb F_2(t_a:a\text{ an atom})\), with the induced action on its indeterminates.

Given a \(K\)-space \(V\) in the model, fix a finite support \(S\) for its structure and let \(H\) be its pointwise stabilizer. The action of \(H\) on \(V\) is semilinear. Write \(V^H=\{v\in V:h(v)=v\text{ for every }h\in H\}\). We show in the ground universe that \(V^H\) spans \(V\) over \(K\). For \(v\in V\), only finitely many pairs disjoint from \(S\) meet a support of \(v\). Let \(P\) be the group of flips on these pairs alone. Pick one atom from each of them, and let \(m\) be the product of their indeterminates. The scalars \(g(m)\), \(g\in P\), are distinct. For \(0\le j<|P|\), the vectors
\[
                  \sum_{g\in P}g(m)^j\,g(v)
\]
are fixed by \(H\). Indeed, for \(h\in H\), let \(p\in P\) be its restriction to the chosen pairs, extended by the identity elsewhere. Then \(hp^{-1}\) fixes a support of \(v\) and fixes the atoms appearing in \(m\). Since the flips commute, \(h(g(m))=(pg)(m)\) and \(h(g(v))=(pg)(v)\). Thus \(h\) permutes the summands by left multiplication by \(p\). After any enumeration \(g_0,\ldots,g_{|P|-1}\) of \(P\), the Vandermonde determinant is \(\prod_{i<j}(g_j(m)-g_i(m))\), which is nonzero. Hence \(v\) lies in the span of these fixed vectors. In the ground universe extract a \(K\)-basis of \(V\) from \(V^H\) and well-order it. Every element of \(H\) fixes each of these basis vectors, so it fixes the well-order relation as well. The basis elements are hereditarily symmetric because they belong to the underlying set of the internal space. The ordered pairs in the well-order are hereditarily symmetric as well. Thus both the basis and its well-order belong to the model. Every finite linear combination of internal scalars and vectors is internal, so the ground-universe basis identities witness the basis property there.
\end{proof}
In this ZFA example the permutations act on the scalars as well as on the vectors. The fixed-field question for pure set theory without Foundation remains separate.

\section*{Declaration of generative AI use}
OpenAI Codex was used to help develop and check the proof, explore auxiliary arguments, and draft and revise the manuscript.

\end{document}